\documentclass[12pt,twoside,reqno]{amsart}

\usepackage{amssymb,amsmath,amstext,amsthm,amsfonts,amscd,xcolor}

\usepackage{dsfont}
\usepackage{amsthm, enumerate}
\usepackage{bm}
\usepackage{mathtools}

\usepackage[ansinew]{inputenc}
\usepackage{graphicx}
\usepackage[mathscr]{eucal}
\usepackage{hyperref}

\newcommand{\R}{\mathbb{R}}

\newcommand{\C}{\mathbb{C}}
\newcommand{\N}{\mathbb{N}}

\newcommand{\SL}{{\rm SL}}
\newcommand{\GL}{{\rm GL}}

\newcommand{\Mat}{{\rm Mat}}

\theoremstyle{plain}
\newtheorem{theorem}{Theorem}[section]
\newtheorem{proposition}{Proposition}[section]

\newtheorem{lemma}[proposition]{Lemma}
\theoremstyle{definition}

\newtheorem{definition}{Definition}[section]
\newtheorem*{theorem*}{Theorem}
\newtheorem*{corollary*}{Corollary}

\theoremstyle{definition}
\newtheorem{remark}{Remark}[section]

\numberwithin{equation}{section}

\newcommand{\abs}[1]{\bigl| #1 \bigr|} % absolute value
\newcommand{\norm}[1]{\lVert#1\rVert} % norm
\newcommand{\normtwo}[1]{% Peter Grill norm @tex.stackexchange.com
{\left\vert\kern-0.25ex\left\vert\kern-0.25ex\left\vert #1
    \right\vert\kern-0.25ex\right\vert\kern-0.25ex\right\vert} }

\makeatletter
\newsavebox\myboxA
\newsavebox\myboxB
\newlength\mylenA

\newcommand*\xoverline[2][0.75]{%
    \sbox{\myboxA}{$\m@th#2$}%
    \setbox\myboxB\null% Phantom box
    \ht\myboxB=\ht\myboxA%
    \dp\myboxB=\dp\myboxA%
    \wd\myboxB=#1\wd\myboxA% Scale phantom
    \sbox\myboxB{$\m@th\overline{\copy\myboxB}$}%  Overlined phantom
    \setlength\mylenA{\the\wd\myboxA}%   calc width diff
    \addtolength\mylenA{-\the\wd\myboxB}%
    \ifdim\wd\myboxB<\wd\myboxA%
       \rlap{\hskip 0.5\mylenA\usebox\myboxB}{\usebox\myboxA}%
    \else
        \hskip -0.5\mylenA\rlap{\usebox\myboxA}{\hskip 0.5\mylenA\usebox\myboxB}%
    \fi}
\makeatother

\newcommand{\id}{{\rm id}}

\newcommand{\Bscr}{\mathscr{B}}

\newcommand\restr[2]{{% we make the whole thing an ordinary symbol
  \left.\kern-\nulldelimiterspace % automatically resize the bar with \right
  #1 % the function
  \vphantom{\big|} % pretend it's a little taller at normal size
  \right|_{#2} % this is the delimiter
  }}
\newcommand{\Prob}{\mathrm{Prob}}

\newcommand{\Lscr}{\mathscr{L}}

\newcommand{\Ker}{\mathrm{Ker}}

\newcommand{\Uscr}{\mathcal{U}}
\newcommand{\Dscr}{\mathscr{D}}

\newcommand{\Lalt}[2]{\Lscr^{{#1}}_{\mathrm{alt}}({#2},\R) }

\title[Analyticity of the Lyapunov exponents]{Analyticity of the Lyapunov exponents}

\date{}

\begin{document}

\author[A. Cai]{Ao Cai}
\address{School of Mathematical Sciences, Soochow University, China
}
\email{acai@suda.edu.cn}

\author[P. Duarte]{Pedro Duarte}
\address{Departamento de Ci\^encias Matem\'aticas and CEMS.UL\\
	Faculdade de Ci\^encias\\
	Universidade de Lisboa\\
	Portugal
}
\email{pmduarte@ciencias.ulisboa.pt}

\author[S. Klein]{Silvius Klein}
\address{Departamento de Matem\'atica, Pontif\'icia Universidade Cat\'olica do Rio de Janeiro (PUC-Rio), Brazil}
\email{silviusk@puc-rio.br}

\begin{abstract}
	We extend a classical result of D. Ruelle~\cite{Rue} on the analyticity of the   Lyapunov exponent for finite-dimensional linear cocycles with dominated splitting  to the setting of  linear cocycles with Banach space fibers and finite dimensional unstable direction.
	
	Besides its intrinsic interest, this result will be used in a forthcoming work on central limit theorems  for certain types of finite dimensional linear cocycles. 
\end{abstract}

\maketitle

\tableofcontents

\section{Introduction and statements}
\label{intro}
 
A linear cocycle is a map on a vector bundle acting linearly on the fibers, usually assumed to be finite dimensional.
In this paper we consider linear cocycles with infinite dimensional fibers.
More precisely, let $\Omega$ be a compact metric space  and let $\tau:\Omega\to\Omega$  be a homeomorphism, referred to as the base dynamics. Let $E$ be  a Banach space  
and consider the trivial bundle $\Omega\times E$.
Let  $\Lscr(E)$ denote the Banach algebra of bounded linear operators on $E$ and let  $C^0(\Omega, \Lscr(E))$ be the space
of continuous maps $A:\Omega\to \Lscr(E)$, which  is a Banach algebra  endowed with the norm
$$
\norm{A}_\infty := \max_{\omega\in \Omega} \norm{A_\omega}
=  \max_{\omega\in \Omega}\sup_{\psi\in E \setminus\{0\} } \frac{\norm{A_\omega\psi}_E}{\norm{\psi}_E}.
$$
Given  $A\in C^0(\Omega, \Lscr(E))$, the bundle map
$F_A:\Omega\times E\to \Omega\times E$,
$$
F_A(\omega, \psi)=(\tau\omega, A_\omega\, \psi),
$$
is referred to as a
\textit{linear cocycle} over the bundle $\Omega\times E$.

The iterates of $F_A$ are given by
$$
F_A^n(\omega, \psi)=(\tau^n\omega, A^n_\omega\, \psi),
$$
where
$$
A_\omega^n\psi:= A_{\tau^{n-1}\omega}\, \cdots\,  A_{\tau\omega}\,  A_{\omega}\, \psi .
$$

Assume that $\Omega$ is a probability space with an $f$-invariant probability measure $\mu$ and that
\[
\int \log^+ \|A_\omega\|\, d\mu(\omega) < \infty .
\]
By Kingman's subadditive ergodic theorem, the limit
\[
L_1(\omega)=\lim_{n\to\infty}\frac{1}{n}\log\|A^n_\omega\|
\]
exists for $\mu$-almost every $\omega$ and it is $f$-invariant. If $(f,\mu)$ is ergodic, then $L_1(\omega)$ is almost surely constant and equals the \emph{top Lyapunov exponent}
\[
L_1(A,\mu)=\lim_{n\to\infty}\frac{1}{n}\int \log\|A^n_\omega\|\,d\mu(\omega),
\]
otherwise this quantity is called the \emph{averaged top Lyapunov exponent}.

In general, the dependence of $L_1(A,\mu)$ on $A$ and $\mu$ can be highly irregular. An early indication of this fact was a dichotomy, discovered by R. Mañé, between the uniform hyperbolicity of an area-preserving diffeomorphism and the discontinuities of its Lyapunov exponent. The proof of this dichotomy was completed by J. Bochi after Mañé's passing, and it is commonly referred to as the Bochi–Mañé dichotomy. A version of this dichotomy for linear cocycles taking values in $\SL_2(\R)$ can be found in Section 9.2 of the book by M. Viana~\cite{Viana-book}.
Even in the context of random linear cocycles, that is, bounded, locally constant cocycles over invertible Bernoulli shifts,  the continuity of the Lyapunov exponent is a subtle issue. See the paper by A. Avila,  A. Eskin and M. Viana~\cite{EAV23}, as well as the references cited therein.

In 1979, D.~Ruelle~\cite{Rue} proved that if $f$ is a homeomorphism on a compact metric space $\Omega$ and $A\in C^0(\Omega,\GL_m(\mathbb{R}))$, then $L_1(A,\mu)$ depends analytically on $A$ provided that the cocycle admits a dominated splitting with one-dimensional unstable direction (see Definition~\ref{def DS}).
In a different context, Y. Peres proved~\cite{Per}
that, for random linear cocycles determined by a finite number of invertible matrices chosen according to specific probability weights, the first Lyapunov exponent is a real-analytic function of the
probability weights. This result was extended by
Bezerra et al.~\cite{BSEH23} to cocycles generated by random compositions of a finite number of quasi-periodic linear cocycles. Recently, A. Amorim, M. Durães, and A. Melo~\cite{ADM26} generalized Y. Peres's main theorem from~\cite{Per} to random cocycles generated by measures with compact support  on the group of invertible matrices, establishing the real analyticity of the first Lyapunov exponent as a function of the generating measure with respect to the total variation distance.

\bigskip

In this note we extend Ruelle's theorem to continuous  linear cocycles (real and complex) over Banach bundles. For simplicity, we address the case of trivial bundles and assume that
$\tau:\Omega\to\Omega$ is a  homeomorphism that preserves an ergodic measure; the general case follows with straightforward modifications. Below we state the main results  of this paper (see Theorems~\ref{teor stability of DS} and~\ref{main theorem} and Proposition~\ref{main corollary}).

Given $m\in \N$, let $\mathscr{DS}_m$ be the set of linear cocycles $A\in C^0(\Omega,\Lscr(E))$ such that $F_{A}:\Omega\times E\to \Omega\times E$ possesses a dominated splitting with an unstable direction of dimension $m$ (see Definition~\ref{def DS}).

\begingroup
\renewcommand{\thetheorem}{A}
\begin{theorem}
	The set $\mathscr{DS}_m$ is open. Furthermore, the mapping that associates each $A\in \mathscr{DS}_m$ with its unique (continuous) dominated splitting invariant under $F_A$ is analytic.
\end{theorem}
\endgroup

\begingroup
\renewcommand{\thetheorem}{B}
\begin{theorem} Under the aforementioned hypotheses and notation, the mapping
	\[
	\mathscr{DS}_1 \ni A \mapsto L_1(A,\mu)
	\]
	is real-analytic. 
\end{theorem}
\endgroup

\begingroup
\renewcommand{\thetheorem}{C}
\begin{theorem} Under the preceding hypotheses and notation, the mapping
\[
\mathscr{DS}_m \ni A \mapsto L_1\left(\wedge_m A, \mu\right) = \sum_{j=1}^m L_j(A,\mu)
\]
is real-analytic, where $L_j(A,\mu)$ denotes the $j$-th Lyapunov exponent of the linear cocycle induced by $A$ on the unstable subbundle of dimension $m$, for $j=1, \ldots, m$.
\end{theorem}
\endgroup

In~\cite{Rue}, dominated splitting is formulated via a continuous family of strictly invariant convex cones, which excludes non-orientable unstable bundles (e.g., a M\"obius strip when $\Omega=\mathbb{S}^1$). We note that
this case can be handled with a minor modification.

Invariant cones, as a means of characterizing hyperbolicity and dominated splitting, have been widely used in the context of Banach spaces; however, a relatively direct adaptation of Ruelle's proof to this infinite-dimensional abstract setting has proven technically difficult. For this reason, we have opted for a cone free approach  in which we transfer the dominated splitting to the adjoint cocycle via duality, subsequently exploiting the finite dimensionality of the unstable direction to determine local dual bases for the unstable subbundle of both the cocycle and its adjoint. This step is fundamental to proving the analytic dependence of the dominated splitting, as presented in Theorem A (Theorem~\ref{teor stability of DS}), where we also prove stability of dominated splitting.

The proof of Theorem B (Theorem~\ref{main theorem})
closely follows Ruelle's approach in~\cite{Rue}.

Finally, using exterior powers of Banach spaces (see~\cite{Ramasinghe2007}) and following~\cite[Section~4.3]{Rue}, we deduce that if the unstable bundle has dimension $m$, then the sum of the first $m$ Lyapunov exponents depends analytically on the cocycle: Theorem C (Proposition~\ref{main corollary}).

\bigskip

\subsection*{Dedication.}  The second author would like to dedicate this paper to the memory of his dear friend and doctoral advisor, Jacob Palis Jr., gratefully acknowledging the friendship, the support and enthusiasm that profoundly marked his scientific journey along the path of Dynamical Systems.

\medskip

\section{Dominated Splitting }

\subsection{Continuous splittings}

A direct sum decomposition $E=E_0\oplus E_1$ into closed subspaces $E_0$ and $E_1$ can be described by projections $\pi_0:E\to E_0$ parallel to $E_1$ and $\pi_1:E\to E_1$ parallel to $E_0$, that is, by the set
\begin{align*}
	\Dscr(E)&:=\left\{ (\pi_0,\pi_1)  \ \colon \
	\pi_0^2=\pi_0,\, \pi_1^2=\pi_1, \right. \\
	&\qquad\qquad  \left.  \pi_1\circ\pi_0=\pi_0\circ\pi_1=0,\, \pi_0+\pi_1=\id_E \right\}.
\end{align*}
In this correspondence,
$$
E_0=\mathrm{Range}(\pi_0)=\Ker(\pi_1), 
\qquad
E_1=\mathrm{Range}(\pi_1)=\Ker(\pi_0).
$$
We endow $\Dscr(E)$ with the metric induced from $\Lscr(E)\times \Lscr(E)$.

\begin{definition}
	\label{def cont solitting} 
	A \textit{continuous splitting of the bundle $\Omega\times E$} is a family of decompositions $E=E_0(\omega)\oplus E_1(\omega)$, $\omega\in \Omega$, such that the map $\omega\mapsto (\pi_0(\omega),\pi_1(\omega))$ is continuous from $\Omega$ to $\Dscr(E)$.
\end{definition}

Let $E^\ast$ denote the dual of $E$ and, for $T\in \Lscr(E)$, let $T^\ast\in \Lscr(E^\ast)$ be the adjoint operator, defined by $T^\ast(\lambda):= \lambda\circ T$.

There is a natural map $\ast:\Dscr(E)\to \Dscr(E^\ast)$,\, $(\pi_0,\pi_1)\mapsto (\pi_0^\ast, \pi_1^\ast)$, which assigns to $E=E_0\oplus E_1$ the dual decomposition
$E^\ast =E_1^\perp \oplus E_0^\perp$, where
\begin{align*}
	E_1^\perp&=\left\{ \lambda\in E^\ast \colon  \lambda(v)=0,  \; \forall v\in E_1 \right\},\\
	E_0^\perp&=\left\{ \lambda\in E^\ast \colon  \lambda(v)=0,  \; \forall v\in E_0 \right\}.
\end{align*}

Since the map $\ast:\Dscr(E)\to \Dscr(E^\ast)$ is continuous, we obtain:

\begin{remark}
	\label{prop dual splitting} 
	The dual of a continuous splitting is a continuous splitting.
\end{remark}

\begin{definition}
	\label{def F invariant splitting} 
	We say that a splitting $\{E=E_0(\omega)\oplus E_1(\omega)\}_{\omega\in \Omega}$ is $F_A$-invariant if
	$$
	A_\omega E_i(\omega)\subseteq E_i(\tau\omega), \qquad \  \text{ for all } \  i=0,1\ \text{ and } \ \omega\in \Omega.
	$$
\end{definition}

\subsection{Dominated splitting }

Denote by $\Dscr(\Omega\times E)$ the space of continuous splittings of the trivial bundle $\Omega\times E$. Then
$$
\Dscr(\Omega\times E)=C^0(\Omega, \Dscr(E))\subset C^0(\Omega, \Lscr(E)\times \Lscr(E) ) .
$$

\begin{definition}
	\label{def DS}
	We say that the cocycle $F_A$ has \textit{dominated splitting} if there exists a continuous $F_A$-invariant splitting $\{E=E_0(\omega)\oplus E_1(\omega)\}$ and constants $C,c>0$ such that for all $n\geq 0$ and $\omega\in \Omega$,
	\begin{itemize}
		\item $\displaystyle \frac{  \norm{A^n_\omega\, \psi_0 }_E }{  \norm{A^n_\omega\, \psi_1 }_E }  \leq C\, e^{-c\, n} \frac{ \norm{\psi_0 }_E } { \norm{\psi_1 }_E }$\;
		for any $\psi_i  \in E_i(\omega)\setminus\{0\}$, $i=0,1$,
		\item $\norm{A_\omega\, \psi }_E \geq C^{-1}\, \norm{\psi }_E$\;  for any $\psi \in E_1(\omega)$.
	\end{itemize}
	In this case we refer to $E_1(\omega)$ as the unstable direction of the splitting. The second condition implies that all Lyapunov exponents on the unstable sub-bundle are finite.
\end{definition}

\begin{definition}
	The adjoint cocycle of $F_A:\Omega\times E\to \Omega\times E$, determined by $A\in C^0(\Omega, \Lscr(E))$, is the cocycle
	$F_A^\ast :\Omega\times E^\ast\to \Omega\times E^\ast$, defined by
	$$
	F_A^\ast(\omega, \eta) = \left(\tau^{-1}\omega, (A_{\tau^{-1}\omega})^\ast\eta \right).
	$$
\end{definition}

\begin{proposition}
	\label{prop adjoint has also DS}
	Given $A\in C^0(\Omega,\Lscr(E))$, if $F_A$ has dominated splitting, then the adjoint cocycle $F_A^\ast$ also has dominated splitting.
	
	Moreover, if $\{E=E_0(\omega)\oplus E_1(\omega)\}$ is the invariant dominated splitting for $F_A$, then
	$\{E^\ast=E_0^\ast(\omega)\oplus E_1^\ast(\omega)\}$, with $E_0^\ast(\omega) := E_1(\omega)^\perp$ and $E_1^\ast(\omega):= E_0(\omega)^\perp$, is the invariant dominated splitting for $F_A^\ast$.
\end{proposition}

\begin{proof}
	By Remark~\ref{prop dual splitting}, $\{ E_0^\ast(\omega)\oplus E_1^\ast(\omega) \}_{\omega\in \Omega}$ is a continuous splitting of $E^\ast$.
	
	We first prove invariance. For $\lambda\in E_0(\omega)^\perp$ and $\psi\in E_0(\tau^{-1}\omega)$, we have $A_{\tau^{-1}\omega}\psi\in E_0(\omega)$, hence
	\begin{align}
		\label{eq Aast inv E0perp}
		\langle \psi, (A_{\tau^{-1}\omega})^\ast \lambda \rangle
		= \langle A_{\tau^{-1}\omega}\psi, \lambda \rangle = 0,
	\end{align}
	which shows that
	$$
	(A_{\tau^{-1}\omega})^\ast E_0(\omega)^\perp \subseteq E_0(\tau^{-1}\omega)^\perp.
	$$
	Similarly,
	$$
	(A_{\tau^{-1}\omega})^\ast E_1(\omega)^\perp \subseteq E_1(\tau^{-1}\omega)^\perp.
	$$
	Thus the splitting is $F_A^\ast$-invariant.
	
	We now verify domination. Let $\eta_0\in E_0^\ast(\omega)=E_1(\omega)^\perp$ and $\eta_1\in E_1^\ast(\omega)=E_0(\omega)^\perp$. Then
	\begin{align*}
		(A^n_{\tau^{-n} \omega})^\ast\, \eta_0 
		&= \eta_0\circ \pi_0^\omega\circ A^n_{\tau^{-n} \omega}
		= \eta_0 \circ A^n_{\tau^{-n} \omega} \circ \pi_0^{\tau^{-n} \omega},\\
		(A^n_{\tau^{-n} \omega})^\ast\, \eta_1 
		&= \eta_1\circ \pi_1^\omega\circ A^n_{\tau^{-n} \omega}
		= \eta_1 \circ A^n_{\tau^{-n} \omega} \circ \pi_1^{\tau^{-n} \omega}.
	\end{align*}
	
	Choose $\psi_0\in E_1(\omega)$ with $\norm{\psi_0}_E=1$ such that
	$\norm{\eta_1}_{E^\ast}=| \eta_1(\psi_0)|$.
	Since $A^n_{\tau^{-n}\omega}$ is invertible on $E_1$, choose $\psi_n\in E_1(\tau^{-n}\omega)$ with $\norm{\psi_n}_E=1$ and
	\[
	A^n_{\tau^{-n}\omega}  \psi_n=\norm{A^n_{\tau^{-n}\omega}  \psi_n}\, \psi_0 .
	\]
	Then
	\begin{align}
		\nonumber
		\norm{ \eta_1\circ  A^n_{\tau^{-n} \omega}  }_{E^\ast}
		& \geq  \abs{ \eta_1 ( A^n_{\tau^{-n} \omega} \psi_n)  } \\
		\label{eq eta1 norm}
		&= \norm{\eta_1}_{E^\ast}\,   \norm{A^n_{\tau^{-n} \omega} \psi_n}_E.
	\end{align}
	
	Using Definition~\ref{def DS}, we obtain
	\begin{align*}
		\frac{ \norm{( A^n_{\tau^{-n} \omega } )^\ast \eta_0}_{E^\ast} }
		{ \norm{( A^n_{\tau^{-n} \omega} )^\ast  \eta_1}_{E^\ast} }
		& = \frac { \norm{\eta_0\circ A^n_{\tau^{-n} \omega } }_{E^\ast} }
		{ \norm{ \eta_1\circ  A^n_{\tau^{-n} \omega}  }_{E^\ast} } \\
		& \leq  \frac { \norm{\eta_0\circ A^n_{\tau^{-n} \omega } \circ \pi_0^{\tau^{-n}\omega}}_{E^\ast} }
		{ \norm{\eta_1}_{E^\ast}\,   \norm{A^n_{\tau^{-n} \omega} \psi_n}_E } \\
		&\leq  \frac{ \norm{\eta_0}_{E^\ast} }{ \norm{\eta_1}_{E^\ast} }
		\frac{ \sup_{\psi_0\in E_0(\tau^{-n}\omega)} \frac{ \norm{A^n_{\tau^{-n}\omega}  \psi_0}_E }{\norm{\psi_0}_E }}
		{ \norm{ A^n_{\tau^{-n}\omega}  \psi_n} }\\
		&\leq \frac{ \norm{\eta_0}_{E^\ast} }{ \norm{\eta_1}_{E^\ast} } \, C\, e^{-c\, n}.
	\end{align*}
	
	Finally, using~\eqref{eq eta1 norm} and the second inequality in Definition~\ref{def DS},
	\begin{align*}
		\norm{ (A_{\tau^{-1} \omega})^\ast \eta_1  }_{E^\ast}
		&= \norm{ \eta_1\circ   A_{\tau^{-1} \omega}  }_{E^\ast} \\
		& \geq  \norm{\eta_1}_{E^\ast} \norm{A_{\tau^{-1} \omega} \psi_1}_E \\
		& \geq C^{-1}\, \norm{\eta_1}_{E^\ast}.
	\end{align*}
	This proves that $F_A^\ast$ has dominated splitting.
\end{proof}

\begin{remark}
	\label{rmk dim E1}
	If $\dim E_1(\omega)\equiv k <\infty$ for all $\omega\in \Omega$, then
	\[
	\dim ( E_1(\omega) ) = \dim ( E_1^\ast(\omega) ).
	\]
\end{remark}

\medskip

 In the proof of the main results we will use the following lemmas. 
 Here $\Lscr_\C(B,E)$ denotes the space of complex bounded linear operators between complex Banach spaces $B$ and $E$, and $\Lscr_\C(E)=\Lscr_\C(E,E)$ the corresponding Banach algebra.
 Note also that  $C^0(\Omega,E)$ is a complex Banach space.
Given complex Banach spaces $E$ and $F$ and an open set $\Uscr\subset E$, a function $f:\Uscr\to F$ is said to be analytic (or holomorphic) if $f$ admits a local Taylor series expansion around each point $a\in \Uscr$, or, equivalently, if $f$ is Fréchet differentiable at every point in $\Uscr$. See~\cite[Section 12.3 and Theorem 14.13]{Chae85}.

 \begin{lemma}
 	\label{analiticity lemma 1}
 	Let $\Omega$ be a compact space, $E$ and $B$ complex Banach spaces, and $\Uscr\subseteq B$ an open set. Let $F:\Uscr\times \Omega\to E$ be continuous. If for each $\omega\in \Omega$ the map
 	\[
 	F_\omega:\Uscr\to E, \qquad F_\omega(a):=F(a,\omega),
 	\]
 	is analytic, then
 	\[
 	\bar f:\Uscr\to C^0(\Omega,E), \qquad \bar f(a)(\omega):=F(a,\omega),
 	\]
 	is analytic.
 \end{lemma}
 
 \begin{proof}
 	Fix $a_0\in \Uscr$ and choose $M<\infty$ such that
 	\[
 	\max_{\omega\in \Omega} |F(a_0,\omega)| < M.
 	\]
 	By continuity of $F$, there exists $r>0$ such that
 	\[
 	|F(a,\omega)|\leq M \quad \text{for all } a\in \bar B(a_0,2r)\subset\Uscr,\ \omega\in \Omega.
 	\]
 	
 	By Cauchy's integral formula, the derivative
 	\[
 	D_1 F:\bar B(a_0,r)\times \Omega\to \Lscr_\C(B,E), 
 	\qquad (D_1F)(a,\omega):=D(F_\omega)_a,
 	\]
 	is continuous and satisfies
 	\begin{equation}
 		\label{eq DF}
 		\norm{ D (F_\omega)_{a} }\leq \frac{M}{2\,\pi\, r^2}
 		\quad \forall (a,\omega)\in \bar B(a_0,r)\times \Omega.
 	\end{equation}
 	
 	Indeed, for $v\in B$ with $\norm{v}=1$, the map $z\mapsto F_\omega(a+zv)$ is defined on $\overline{\mathbb{D}}(0,r)$ and
 	\[
 	D(F_\omega)_a(v)
 	= \frac{d}{dz}F_\omega(a+zv)\big|_{z=0}
 	= \frac{1}{2\pi i}\oint_{|\zeta|=r}\frac{F_\omega(a+\zeta v)}{|\zeta|^2}\,d\zeta.
 	\]
 	This yields both continuity of $D_1F$ and estimate~\eqref{eq DF}. Since $a_0$ is arbitrary, $D_1F$ is continuous on $\Uscr\times\Omega$ and locally bounded.
 	
 	For each $a\in\Uscr$, define
 	\[
 	L_a:B\to C^0(\Omega,E), \qquad L_a(v)(\omega):=(D_1F)(a,\omega)(v).
 	\]
 	Then $L_a$ is complex linear and
 	\[
 	\norm{L_a}=\max_{\omega\in\Omega}\norm{(D_1F)(a,\omega)},
 	\]
 	so $L_a$ is bounded. Its continuity in $a$ follows from that of $D_1F$.
 	
 	Finally,
 	\begin{align*}
 		\norm{\bar f(a+v)-\bar f(a)-L_a(v)}_\infty
 		&= \max_{\omega\in\Omega} \norm{F_\omega(a+v)-F_\omega(a)-(DF_\omega)_a(v)}\\
 		&\le \norm{v}\, \max_{\omega\in\Omega} \int_0^1 
 		\norm{(D_1F)(a+sv,\omega)-(D_1F)(a,\omega)}\,ds,
 	\end{align*}
 	which shows that $\bar f$ is analytic at $a$ with derivative $(D\bar f)_a=L_a$.
 \end{proof}
 
 \begin{lemma}
 	\label{analiticity lemma 2}
 	Let $\Omega$ be a compact space and $\{\Omega_i\}_{i=1}^m$ an open cover. Let $E$ and $B$ be complex Banach spaces, $\Uscr\subseteq B$ open, and
 	\[
 	f:\Uscr\to C^0(\Omega,E), \qquad a\mapsto f^a.
 	\]
 	For each $i=1,\dots,m$, define
 	\[
 	f_i:\Uscr\to C^0(\overline{\Omega_i},E), 
 	\qquad 
 	f_i(a):=f^a|_{\overline{\Omega_i}}.
 	\]
 	If each $f_i$ is analytic, then $f$ is analytic.
 \end{lemma}
 
 \begin{proof}
 	Let $\{\rho_i\}_{i=1}^m$ be a continuous partition of unity subordinated to $\{\Omega_i\}$. Then
 	\[
 	f^a(\omega)=\sum_{i=1}^m \rho_i(\omega)\, f_i^a(\omega).
 	\]
 	Define extension operators
 	\[
 	L_i:C^0(\overline{\Omega_i},E)\to C^0(\Omega,E), \qquad L_i(g)=\rho_i\, g.
 	\]
 	Each $L_i$ is complex linear and bounded, hence $L_i\circ f_i$ is analytic. Since $f=\sum_{i=1}^m L_i\circ f_i$, it follows that $f$ is analytic.
 \end{proof}

\medskip

The next result establishes the stability and analyticity of dominated splitting under the condition that the unstable direction is finite dimensional.

\begin{theorem}
	\label{teor stability of DS}
	Given $A_0\in C^0(\Omega,\Lscr(E))$ such that the linear cocycle $F_{A_0}:\Omega\times E\to \Omega\times E$ has a dominated splitting with finite-dimensional unstable direction, $\dim E_1(\omega)\equiv m$, there exists a neighborhood $\Uscr\subseteq C^0(\Omega,\Lscr(E))$ of $A_0$ such that:
	\begin{enumerate}
		\item $F_A$ has dominated splitting for all $A\in \Uscr$;
		\item the map
		\[
		\Uscr\ni A \mapsto \{ E_0^A(\omega)\oplus E_1^A(\omega) \}_{\omega\in \Omega}\in \Dscr(\Omega\times E),
		\]
		which assigns to each cocycle $A\in \Uscr$ its unique $F_A$-invariant continuous dominated splitting, is analytic.
	\end{enumerate}
\end{theorem}

\smallskip

The families $\{E_0(\omega)\}_{\omega\in \Omega}$ and $\{E_1(\omega)\}_{\omega\in \Omega}$
of closed linear subspaces of $E$ determine vector sub-bundles
$$
\tilde E_i:=\{ (\omega, \psi)\in\Omega\times E \colon \psi\in E_i(\omega) \}, \quad i=0,1.
$$
For $i,j\in \{0,1\}$, let $\Gamma^0_\tau(\tilde E_i, \tilde E_j)$ denote the space of
vector bundle morphisms over the homeomorphism $\tau:\Omega\to \Omega$, that is,
continuous maps
$$
\Phi:\tilde E_i\to \tilde E_j, \quad \Phi(\omega, \psi)=(\tau \omega, \Phi_\omega \psi),
$$
where $\Phi_\omega:E_i(\omega)\to E_j(\tau\omega)$ is bounded and linear for all $\omega\in \Omega$.

Let $\{ (\pi^\omega_0, \pi^\omega_1)\}_{\omega\in \Omega}$ be the projections associated
to the continuous splitting $\{E=E_0(\omega)\oplus E_1(\omega) \}_{\omega\in \Omega}$.
We identify $\Gamma^0_\tau(\tilde E_i, \tilde E_j)$ with the closed subspace of
$C^0(\Omega, \Lscr(E))$ consisting of families $\{\tilde \Phi_\omega:E\to E\}_{\omega\in\Omega}$
satisfying
$$
\tilde \Phi_\omega= \pi_j^{\tau \omega} \circ \tilde \Phi_\omega \circ \pi_i^\omega
\quad \forall\, \omega\in \Omega,\ i,j=0,1.
$$
These relations imply $\tilde \Phi_\omega(E_i(\omega))\subseteq E_j(\tau\omega)$
and that $\tilde \Phi_\omega$ vanishes on the complement of $E_i(\omega)$
in $E=E_0(\omega)\oplus E_1(\omega)$.
In particular, $\Gamma^0_\tau(\tilde E_i, \tilde E_j)$ is a Banach space.

\begin{proof}[Proof of Theorem~\ref{teor stability of DS}]
Assume that $E$ is a complex Banach space and let $\Lscr(E)=\Lscr_\C(E)$ denote the algebra
of bounded linear operators on $E$. Fix $A_0\in C^0(\Omega,\Lscr(E))$ with dominated
splitting, and let $\{E=E_0(\omega)\oplus E_1(\omega) \}_{\omega\in \Omega}$ be the
	$F_{A_0}$-invariant continuous splitting. For $A\in C^0(\Omega,\Lscr(E))$ near $A_0$,
	represent $F_A:\tilde E_0\oplus \tilde E_1 \to \tilde E_0\oplus \tilde E_1$ as a
	$2\times 2$ block matrix of vector bundle morphisms $\Phi_{ij}\in \Gamma^0_\tau(\tilde E_j, \tilde E_i)$:
	$$ F_A = \begin{bmatrix} \Phi_{00} & \Phi_{01} \\ \Phi_{10} & \Phi_{11} \end{bmatrix}, \qquad
	\Phi_{ij} = \{\pi^{\tau \omega}_i\circ A_\omega \circ \pi^\omega_j \}_{\omega\in\Omega},
	\quad i,j\in \{0,1\}. $$
	
	Given $L\in \Gamma^0_{\id}(\tilde E_1, \tilde E_0)$, the range of
	$$  \hat L = \begin{bmatrix} L \\ I \end{bmatrix}
	\in \Gamma^0_\id(\tilde E_1, \tilde E_0\oplus \tilde E_1)  $$
	is the graph sub-bundle
	$$\tilde L=\left\{ (\omega,  L_\omega\psi +   \psi )\colon \psi\in E_1(\omega) \right\},$$
	which is isomorphic to $\tilde E_1$. The image $F_A(\tilde L)$ is then the graph of
	\begin{align}
		\label{eq Graph Transform}
		\mathscr{T}_A(L)_\omega = \left[\,(\Phi_{00} L+\Phi_{01})\,
		(\Phi_{10} L + \Phi_{11})^{-1}\,\right]_{\tau^{-1}\omega},
	\end{align}
	where $\mathscr{T}_A\colon \Gamma^0_\id(\tilde E_1, \tilde E_0)\to \Gamma^0_\id(\tilde E_1, \tilde E_0)$
	is well-defined for all $A$ in a small neighborhood $\Uscr$ of $A_0$. The continuation
	$A\mapsto \tilde E_1^A$ of the invariant sub-bundle is precisely the family of fixed points of
	$\{\mathscr{T}_A\}_{A\in \Uscr}$.
	
	For $\Uscr$ sufficiently small,
	$$ \max\{ \norm{\Phi_{10}}_\infty, \,  \norm{\Phi_{01}}_\infty  \}\ll 1, $$
	so $\mathscr{T}_A$ is well-defined on $\Gamma^0_\id(\tilde E_1, \tilde E_0)$.
	At $A=A_0$, both off-diagonal blocks vanish and $\mathscr{T}_{A_0}$ becomes the linear operator
	$$ \mathscr{T}_{A_0} (L)= \Phi_{00}\, L\, \Phi_{11}^{-1}, $$
	which is contracting since
	\[ \mathscr{T}_{A_0}^n (L)= \Phi_{00}^n\, L\, \Phi_{11}^{-n} \qquad \forall\, n\in\N  \]
	and the first inequality in Definition~\ref{def DS} gives, for all $n\in \N$,
	\[ \norm{\Phi_{00}^n}\, \norm{\Phi_{11}^{-n} }  \leq C\, e^{-c\, n} \ll 1.\]

Hence for each $A\in \Uscr$ there exists a unique fixed point $L_A$ of $\mathscr{T}_A$, depending
analytically  on $A$. Indeed, the map
$$ G:\Uscr\times \Gamma^0_\id(\tilde E_1, \tilde E_0)\to \Gamma^0_\id(\tilde E_1, \tilde E_0),
\quad G(A,L)=L-\mathscr{T}_A(L) $$
is analytic, since the two factors in~\eqref{eq Graph Transform} depend linearly on $L$
and analytically on $A$, and both inversion and composition are analytic. By the Implicit
Function Theorem, the fixed point map
$$ \Uscr\ni A\mapsto L_A\in \Gamma^0_\id(\tilde E_1, \tilde E_0) $$
is analytic, i.e., the continuation $\Uscr\ni A\mapsto \tilde E_1^A$ of the invariant
sub-bundle $\tilde E_1^{A_0}$ is analytic. Applying the same argument to the adjoint
cocycle $F^\ast_A:\Omega\times E^\ast \to \Omega\times E^\ast$ (which also has dominated
splitting by Proposition~\ref{prop adjoint has also DS}), the continuation
$\Uscr\ni A\mapsto (\tilde E_1^\ast)^A=(E_0^A)^\perp$ is likewise analytic.

To prove that this splitting is continuous and depends analytically on $A$, we use the finite-dimensionality assumption $\dim (E_1^{A_0}(\omega)) \equiv m$ for all $\omega \in \Omega$. The graph transform argument shows that $\dim (E_1^{A}(\omega)) \equiv m$ for all $A \in \Uscr$. By Proposition~\ref{prop adjoint has also DS} and Remark~\ref{rmk dim E1}, it also follows that $\dim ((E_1^\ast)^{A}(\omega)) \equiv m$ for all $\omega \in \Omega$ and $A \in \Uscr$.

For each $\omega_0 \in \Omega$, fix a basis $\Bscr^{A_0}(\omega_0) := (\varphi^{A_0}_1, \ldots, \varphi^{A_0}_m)$ of $E^{A_0}(\omega_0)$. 
Let $\{L_A\}_{A \in \Uscr}$ be the analytic family of fixed points of the graph transform operators $\mathscr{T}_A$. 
Denote by $\{\pi_i^{0,\omega}\}_{\omega}$, $i=0,1$, the families of projections associated with the continuous splitting $\{ E_0^{A_0}(\omega) \oplus E_1^{A_0}(\omega)\}_{\omega \in \Omega}$ at $A_0$. Then
\[
\Bscr^{A_0}(\omega) := \left( \pi_1^{0,\omega} \varphi^{A_0}_i \right)_{1 \le i \le m}
\]
defines a continuous frame of bases of $E^{A_0}_1(\omega)$ for all $\omega$ in a neighborhood $\Omega_{\omega_0}$ of $\omega_0$.
Hence,
\[
\Bscr^A(\omega) := \left( L_{A,\omega}(\pi_1^{0,\omega} \varphi^{A_0}_i) +  \pi_1^{0,\omega} \varphi^{A_0}_i  \right)_{1 \le i \le m}
\]
defines a continuous map $\Uscr \times \Omega_{\omega_0} \to E^m$,
\[
(A,\omega) \mapsto \Bscr^A(\omega) = \left( \varphi^A_1(\omega), \ldots, \varphi^A_m(\omega) \right),
\]
such that for all $\omega \in \Omega_{\omega_0}$:
\begin{itemize}
	\item $A \mapsto \Bscr^A(\omega)$ is analytic on $\Uscr$;
	\item $\Bscr^A(\omega)$ is a basis of $E_1^A(\omega)$;
	\item this family extends the basis $\Bscr^{A_0}(\omega_0)$ to all $(A,\omega) \in \Uscr \times \Omega_{\omega_0}$.
\end{itemize}

The space $(E_1^\ast)^A(\omega) = E_0^A(\omega)^\perp$ is naturally identified with the dual of $E_1^A(\omega)$. 
Repeating the previous argument for the dual bundle $E_1^\ast$, there exists a continuous map 
$\Uscr_{\omega_0} \times \Omega_{\omega_0} \to (E^\ast)^m$, defined on a possibly smaller neighborhood $\Uscr_{\omega_0} \times \Omega_{\omega_0} \subseteq \Uscr \times \Omega$ of $(A_0,\omega_0)$,
\[
(A,\omega) \mapsto (\Bscr')^A(\omega) = \left( \zeta^A_1(\omega), \ldots, \zeta^A_m(\omega) \right),
\]
such that for all $\omega \in \Omega_{\omega_0}$:
\begin{itemize}
	\item $(\Bscr')^{A_0}(\omega_0)$ is the dual basis of $\Bscr^{A_0}(\omega_0)$;
	\item $A \mapsto (\Bscr')^A(\omega)$ is analytic on $\Uscr_{\omega_0}$;
	\item $(\Bscr')^A(\omega)$ is a basis of $(E_1^\ast)^A(\omega)$.
\end{itemize}
Next, consider the family of matrices
\[
M^A_\omega = \left[\, \langle \varphi_i^A(\omega), \, \zeta_j^A(\omega) \rangle \,\right]_{1 \le i,j \le m} \in \Mat_{m \times m}(\R).
\]
Since $(\Bscr')^{A_0}(\omega_0)$ is the dual basis of $\Bscr^{A_0}(\omega_0)$, we have $M^{A_0}_{\omega_0} = I$. Hence, possibly after shrinking the neighborhood $\Uscr_{\omega_0} \times \Omega_{\omega_0}$ of $(A_0,\omega_0)$, the matrix $M^A_\omega$ is invertible for all $(A,\omega) \in \Uscr_{\omega_0} \times \Omega_{\omega_0}$.

Let $c^A_{ij}(\omega)$ denote the entries of the inverse matrix
\[
\left[\, c^A_{ij}(\omega) \,\right]_{1 \le i,j \le m} := (M^A_\omega)^{-1},
\]
and define the linear forms
\[
\eta^A_j(\omega) := \sum_{k=1}^m c^A_{kj}(\omega)\, \zeta_k^A(\omega), \quad j = 1, \ldots, m,
\]
which form the dual basis of $\Bscr^A(\omega)$:
\[
(\Bscr^\ast)^A(\omega) := \left( \eta^A_1(\omega), \ldots, \eta^A_m(\omega) \right).
\]
Indeed, for all $i,j = 1, \ldots, m$,
\begin{align*}
	\langle \varphi^A_i(\omega), \eta^A_j(\omega) \rangle
	&= \sum_{k=1}^m c^A_{kj}(\omega)\, \langle \varphi^A_i(\omega), \zeta_k^A(\omega) \rangle \\
	&= \left(\, M^A_\omega (M^A_\omega)^{-1} \,\right)_{ij} = \delta_{ij}.
\end{align*}
Hence, the projection morphisms $(\pi_0^{A,\omega}, \pi_1^{A,\omega})$ associated with the continuous splitting 
$E = E_0^A(\omega) \oplus E_1^A(\omega)$ are given by
\begin{align}
	\label{eq1 pi0} 
	\pi^{A,\omega}_1(\psi) &= \sum_{j=1}^m \langle \psi, \, \eta_j^A(\omega) \rangle\, \varphi^A_j(\omega), \\
	\label{eq1 pi1} 
	\pi^{A,\omega}_0(\psi) &= \psi - \sum_{j=1}^m \langle \psi, \, \eta_j^A(\omega) \rangle\, \varphi^A_j(\omega).
\end{align}
Note that $\pi_1^{A,\omega}$ is a projection, since
\begin{align*}
	(\pi_1^{A,\omega})^2(\psi)
	&= \sum_{j=1}^m \langle \psi, \, \eta_j^A(\omega) \rangle\, \pi_1^{A,\omega}(\varphi^A_j(\omega)) \\
	&= \sum_{j=1}^m \langle \psi, \, \eta_j^A(\omega) \rangle\, \sum_{l=1}^m \langle \varphi^A_j(\omega), \, \eta_l^A(\omega) \rangle\, \varphi^A_l(\omega) \\
	&= \sum_{j=1}^m \langle \psi, \, \eta_j^A(\omega) \rangle\, \sum_{l=1}^m \delta_{jl}\, \varphi^A_l(\omega) \\
	&= \sum_{j=1}^m \langle \psi, \, \eta_j^A(\omega) \rangle\, \varphi^A_j(\omega)
	= \pi_1^{A,\omega}(\psi).
\end{align*}
Its range is $E_1^A(\omega)$, i.e., the span of $\varphi^A_1(\omega), \ldots, \varphi^A_m(\omega)$, and its kernel is
\begin{align*}
	\Ker(\pi^{A,\omega}_1) = \bigcap_{j=1}^m \eta_j^A(\omega)^\perp = (E_1^\ast)^A(\omega)^\perp = E_0^A(\omega).
\end{align*}
Thus, $\pi_1^{A,\omega}$ defined in~\eqref{eq1 pi0} is the projection onto $E_1^A(\omega)$ parallel to $E_0^A(\omega)$. Consequently, $\pi_0^{A,\omega}$ defined in~\eqref{eq1 pi1} is the complementary projection onto $E_0^A(\omega)$ parallel to $E_1^A(\omega)$.

The explicit formulas~\eqref{eq1 pi0} and~\eqref{eq1 pi1} show that the map
\[
\Uscr_{\omega_0} \times \overline{\Omega_{\omega_0}} \ni (A,\omega) \mapsto (\pi_0^{A,\omega}, \pi_1^{A,\omega}) \in \Dscr(E)
\]
is continuous, and analytic in $A \in \Uscr_{\omega_0}$.

By compactness of $\Omega$, there exist $\omega_1, \ldots, \omega_k \in \Omega$ such that, writing $\Uscr_i := \Uscr_{\omega_i}$ and $\Omega_i := \Omega_{\omega_i}$ for $i=1,\ldots,k$, we have
$\Omega=\cup_{i=1}^k \Omega_i$. On the other hand setting $\Uscr= \cap_{i=1}^k \Uscr_i$,
the local splittings
\[
F_i : \Uscr \to C^0(\overline{\Omega_i}, \Dscr(E)), 
\qquad 
F_i(A) := \left\{ (\pi_0^{A,\omega}, \pi_1^{A,\omega}) \right\}_{\omega \in \overline{\Omega_i}},
\]
are analytic by Lemma~\ref{analiticity lemma 1}. Finally, by Lemma~\ref{analiticity lemma 2}, the global invariant splitting
\[
F : \Uscr \to C^0(\Omega, \Dscr(E)) = \Dscr(\Omega \times E), 
\qquad 
F(A) := \left\{ (\pi_0^{A,\omega}, \pi_1^{A,\omega}) \right\}_{\omega \in \Omega},
\]
depends analytically on $A \in \Uscr$.

To conclude, since $F_{A_0}$ has a dominated splitting, there exist $n_0 \ge 1$ and constants $0 < \theta < 1$, $C < \infty$ such that for all $\omega \in \Omega$:
\begin{itemize}
	\item $\displaystyle \frac{\norm{(A_0)^{n_0}_\omega\, \psi_0 }_E}{\norm{(A_0)^{n_0}_\omega\, \psi_1 }_E}
	\le \theta\, \frac{\norm{\psi_0 }_E}{\norm{\psi_1 }_E}$ 
	\quad $\forall\; \psi_i \in E_i^{A_0}(\omega)\setminus\{0\}$, $i=0,1$;
	\item $\norm{(A_0)_\omega\, \psi }_E \ge C^{-1}\, \norm{\psi }_E$
	\quad $\forall\; \psi \in E_1^{A_0}(\omega)$.
\end{itemize}
By continuity, shrinking $\Uscr$ if necessary, for all $A \in \Uscr$ and $\omega \in \Omega$,
\begin{align*}
	\frac{\norm{A^{n_0}_\omega\, \psi_0 }_E}{\norm{A^{n_0}_\omega\, \psi_1 }_E}
	&\le \theta^{\frac{1}{2}}\, \frac{\norm{\psi_0 }_E}{\norm{\psi_1 }_E},
	\quad \forall\; \psi_i \in E_i^{A}(\omega)\setminus\{0\},\ i=0,1, \\
	\norm{A^{n_0}_\omega\, \psi }_E
	&\ge C^{-\frac{1}{2}}\, \norm{\psi}_E,
	\quad \forall\; \psi \in E_1^{A}(\omega),
\end{align*}
where $0 < \theta < \theta^{\frac{1}{2}} < 1$. This shows that $F_A$ also has a dominated splitting for all $A \in \Uscr$.
\end{proof}

\section{Analiticity of the Lyapunov Exponent }

The following result holds for both real and complex cocycles.

\begin{theorem}
	\label{main theorem}
	Let $\tau : \Omega \to \Omega$ be an ergodic homeomorphism of a compact metric space $\Omega$, with respect to a probability measure $\mu \in \Prob(\Omega)$, and let $E$ be a Banach space. Define the open set
	\begin{align*}
		\mathscr{DS}_1 
		= &\Big\{ A \in C^0(\Omega, \Lscr(E)) \colon F_A \text{ admits a dominated splitting } \\
			& \hspace{3cm}  \text{ with a $1$-dimensional unstable direction} \Big\}.
	\end{align*}
	Then the map
	\[
	\mathscr{DS}_1 \ni A \mapsto L_1(A,\mu)
	\]
	is real analytic.
\end{theorem}

\begin{proof}
Without loss of generality, assume that $E$ is a complex Banach space and that $C^0(\Omega, \Lscr(E))$ denotes the space of complex linear cocycles over the trivial bundle $\Omega \times E$. The real case follows by complexification.

Fix $A_0 \in \mathscr{DS}_1$, an open cover $\{\Omega_i\}_{i=1}^m$ of $\Omega$, and local sections $\varphi_i^A \in C^0(\Omega_i, E)$ of $E_1^A$ and $\eta_i^A \in C^0(\Omega_i, E^\ast)$ of $(E_1^\ast)^A$, normalized by
\[
\langle \varphi_i^A(\omega), \eta_i^A(\omega) \rangle = 1 \quad \forall\, \omega \in \overline{\Omega_i}.
\]
After restricting to a sufficiently small neighborhood $\Uscr$ of $A_0$, these sections can be chosen to depend analytically on $A \in \Uscr$. Moreover, we may assume
\[
\varphi_i^A(\omega) = \pm \varphi_j^A(\omega)
\quad \text{for all } \omega \in \Omega_i \cap \Omega_j,\ i \ne j,
\]
which, by $1$-dimensionality, implies
\[
\eta_i^A(\omega) = \pm \eta_j^A(\omega)
\quad \text{for all } \omega \in \Omega_i \cap \Omega_j.
\]

The strategy is to derive an explicit formula, analytic in $A \in \Uscr$, for the derivative of the Lyapunov exponent.

Since $E_1^A$ is a $1$-dimensional $F_A$-invariant subbundle,
\begin{align*}
	L_1(A,\mu)
	&= \lim_{n \to \infty} \frac{1}{n} \int \log \left| \langle A^n(\omega)\varphi^A(\omega), \eta^A(\tau^n \omega) \rangle \right| \, d\mu(\omega)\\
	&= \lim_{n \to \infty} \frac{1}{n} f_n(A),
\end{align*}
where
\begin{align*}
	f_n(A) := \frac{1}{n} \int \log \left| \langle A^n(\omega)\varphi^A(\omega), \eta^A(\tau^n \omega) \rangle \right| \, d\mu(\omega).
\end{align*}
The index $i$ is omitted, since
\[
\left| \langle A^n(\omega)\varphi_i^A(\omega), \eta_i^A(\tau^n \omega) \rangle \right|
\]
is independent of $i$ on overlaps.

Before differentiating $f_n$, note that $C^0(\Omega, \Lscr(E))$ is a Banach algebra under cocycle composition,
\[
(A \circ B)(\omega) = A(\tau \omega)\, B(\omega).
\]
By invariance of $E_1^A$ and $(E_1^\ast)^A$, there exists a continuous function $h : \Omega \to \R$ such that, for all $A \in \Uscr$ and $\omega \in \Omega$,
\begin{align}
	\label{eq invar 1}
	A(\omega)\varphi^A(\omega) &= \pm e^{h(\omega)} \varphi^A(\tau \omega), \\
	\label{eq invar *}
	A(\omega)^\ast \eta^A(\tau \omega) &= \pm e^{h(\omega)} \eta^A(\omega).
\end{align}
Indices are omitted, and the same function $h$ appears in both identities by duality.

Differentiating $f_n$ at $A \in \Uscr$ in the direction $B \in C^0(\Omega, \Lscr(E))$ gives
\[
(D f_n)_A(B)
= \frac{1}{n} \int \sum_{k=1}^n 
\frac{\langle (A^{n-k} \circ B \circ A^{k-1})(\omega)\varphi^A(\omega), \eta^A(\tau^n \omega) \rangle}
{\langle A^n(\omega)\varphi^A(\omega), \eta^A(\tau^n \omega) \rangle}
\, d\mu(\omega).
\]
Using~\eqref{eq invar 1} and~\eqref{eq invar *}, common factors cancel:
\begin{align*}
	(D f_n)_A(B)
	&= \frac{1}{n} \int \sum_{k=1}^n 
	\frac{\langle A^{n-k}(\tau^k \omega) B(\tau^{k-1}\omega)\varphi^A(\tau^{k-1}\omega), \eta^A(\tau^n \omega) \rangle}
	{\langle A^{n-k}(\tau^k \omega) A(\tau^{k-1}\omega)\varphi^A(\tau^{k-1}\omega), \eta^A(\tau^n \omega) \rangle}
	\, d\mu(\omega) \\
	&= \frac{1}{n} \int \sum_{k=1}^n 
	\frac{\langle B(\tau^{k-1}\omega)\varphi^A(\tau^{k-1}\omega), [A^{n-k}(\tau^k \omega)]^\ast \eta^A(\tau^n \omega) \rangle}
	{\langle A(\tau^{k-1}\omega)\varphi^A(\tau^{k-1}\omega), [A^{n-k}(\tau^k \omega)]^\ast \eta^A(\tau^n \omega) \rangle}
	\, d\mu(\omega) \\
	&= \frac{1}{n} \int \sum_{k=1}^n 
	\frac{\langle B(\tau^{k-1}\omega)\varphi^A(\tau^{k-1}\omega), \eta^A(\tau^k \omega) \rangle}
	{\langle A(\tau^{k-1}\omega)\varphi^A(\tau^{k-1}\omega), \eta^A(\tau^k \omega) \rangle}
	\, d\mu(\omega) \\
	&= \int 
	\frac{\langle B(\omega)\varphi^A(\omega), \eta^A(\tau \omega) \rangle}
	{\langle A(\omega)\varphi^A(\omega), \eta^A(\tau \omega) \rangle}
	\, d\mu(\omega),
\end{align*}
where the last step follows from Birkhoff's ergodic theorem.

Define $\Phi : \Uscr \times C^0(\Omega, \Lscr(E)) \to C^0(\Omega, \R)$ by
\[
\Phi(A,B)(\omega)
:= \frac{\langle B(\omega)\varphi^A(\omega), \eta^A(\tau \omega) \rangle}
{\langle A(\omega)\varphi^A(\omega), \eta^A(\tau \omega) \rangle}.
\]
This expression is independent of the index choice, since the signs cancel. As $\Phi$ is linear in $B$ and analytic in $(A,B)$, the differential
\[
Df_n : \Uscr \to C^0(\Omega, \Lscr(E))^\ast, 
\qquad 
Df_n(A) = \left[ B \mapsto \int \Phi(A,B)\, d\mu \right],
\]
is analytic.

Therefore, the Lyapunov exponent $\chi : \Uscr \to \R$,
\[
\chi(A) = L_1(A,\mu) = \lim_{n \to \infty} f_n(A),
\]
is analytic, with differential
\[
(D\chi)_A(B) = \int \Phi(A,B)\, d\mu.
\]
This proves that $\chi$ is analytic.
\end{proof}

We now extend the previous result to the case where the unstable direction becomes finite instead of one dimensional.

\begin{proposition}
	\label{main corollary}
	Let $\tau:\Omega\to \Omega$, $\mu$, and $E$ be as in Theorem~\ref{main theorem}, and define the open set
\begin{align*}
	\mathscr{DS}_m& =\left\{ A\in C^0(\Omega, \Lscr(E))\colon \, F_A \text{ has dominated splitting with  } \right.\\
	& \hspace{4cm}  \left. \text{ unstable } m \text{-dimensional direction}\ \right\} .
\end{align*} 
	Then the function  
	\[
	\mathscr{DS}_m \ni A \mapsto \sum_{j=1}^m L_j(A,\mu)
	\]
	is real analytic.
\end{proposition}

\begin{proof} 
We use the exterior power Banach space $\wedge_m E = (\wedge_m E)_\vee$ introduced in~\cite{Ramasinghe2007}, endowed with Grothendieck's injective norm $\norm{\cdot}_\vee$. In this construction, $\wedge_m E$ is a closed subspace of
\[
\wedge_m E^{\ast\ast}:=\Lalt{m}{E^\ast},
\]
the space of alternating $m$-linear forms $\xi:(E^\ast)^m\to\R$ on the dual space $E^\ast$.

A cocycle $A\in C^0(\Omega, \Lscr(E))$ induces an adjoint cocycle $A^\ast\in C^0(\Omega, \Lscr(E^\ast))$, acting by pull-back on $1$-forms along $\tau^{-1}:\Omega\to \Omega$. Its adjoint defines a continuous cocycle
\[
A^{\ast\ast}\in C^0(\Omega, \Lscr(E^{\ast\ast}))
\]
over $\tau$, which extends the action of $A$ to $\Omega\times E^{\ast\ast}$ via the canonical embedding $E\subset E^{\ast\ast}$. This cocycle acts by pull-back on linear forms on $E^\ast$. Similarly, $A^{\ast\ast}$ acts on $\wedge_m E^{\ast\ast}=\Lalt{m}{E^\ast}$, inducing a continuous cocycle
\[
\wedge_m A^{\ast\ast}\in C^0\bigl(\Omega, \Lscr(\wedge_m E^\ast)\bigr).
\]
The cocycle $\wedge_m A$ is the restriction of $\wedge_m A^{\ast\ast}$ to the closed subspace $\wedge_m E\subset \wedge_m E^{\ast\ast}$, and is therefore continuous.

Given $A\in \mathscr{DS}_m$, let $\pi^A_1\in C^0(\Omega, \Lscr(E))$ be the bundle morphism such that $\pi^A_1(\omega):E\to E^A_1(\omega)$ is the projection onto the $m$-dimensional fiber $E^A_1(\omega)$ parallel to $E^A_0(\omega)$. By Theorem~\ref{teor stability of DS}, this morphism depends analytically on $A\in \mathscr{DS}_m$. By functoriality,
\[
\left( \wedge_m \pi^A_1(\omega)\right)^2
= \wedge_m \pi^A_1(\omega)  \circ  \wedge_m \pi^A_1(\omega)
= \wedge_m \bigl( \pi^A_1(\omega)^2 \bigr)
= \wedge_m \pi^A_1(\omega),
\]
so $\wedge_m \pi^A_1(\omega)$ is a projection onto the $1$-dimensional subspace $\wedge_m E^A_1(\omega)$. Thus, up to the natural identification of $\wedge_m E^A_1(\omega)$ as a subspace of $\wedge_m E$, we obtain the continuous $\wedge_m A$-invariant splitting
\[
\wedge_m E = \mathrm{Ker}(\wedge_m \pi^A_1(\omega)) \oplus \wedge_m E^A_1(\omega).
\]
Indeed, for $\xi\in \mathrm{Ker}(\wedge_m \pi^A_1(\omega))$,
\begin{align*}
	\wedge_m \pi_1^A(\tau\omega) \, \wedge_m A_\omega \, \xi &=
	\wedge_m \left( \pi_1^A(\tau\omega) \circ A_\omega\right)  \, \xi \\
	&= \wedge_m \left( A_\omega\circ \pi^A_1(\omega) \right)  \, \xi \\
	&= \wedge_m A_\omega  \, \underbrace{ \wedge_m \pi_1^A(\omega) \, \xi }_{=0}  = 0,
\end{align*}
so $\wedge_m A_\omega\, \xi\in \mathrm{Ker}(\wedge_m \pi^A_1(\tau\omega))$.

It remains to show that $\wedge_m A$ has a dominated splitting with respect to this decomposition. The case $m=1$ follows from Proposition~\ref{prop adjoint has also DS}. By this result, the adjoint cocycle $A^\ast \in C^0(\Omega, \Lscr(E^\ast))$ has dominated splitting. It therefore suffices to prove that $\wedge_m A^\ast\in C^0(\Omega, \Lscr(\wedge_mE^\ast))$ has dominated splitting. Applying this to $\wedge_m A^{\ast\ast}$ on $\wedge_m E^{\ast\ast}$ and restricting to $\wedge_m E$, we conclude that $\wedge_m A$ also has dominated splitting.

Since $F_{A^\ast}$ has a dominated splitting, both inequalities in Definition~\ref{def DS} hold. Let
\[
E^\ast = E_0^\ast(\omega)\oplus E_1^\ast(\omega) \qquad (\omega\in\Omega)
\]
be the associated continuous $F_{A^\ast}$-invariant splitting, given by the projections $(\pi_0^\ast(\omega), \pi_1^\ast(\omega))$.

The cocycle $F_{\wedge_m A^\ast}:\Omega\times \wedge_m E^\ast\to \Omega\times \wedge_m E^\ast$, where
\[
\wedge_m E^\ast = \Lalt{m}{E},
\]
acts by pull-back:
\[
F_{\wedge_m A^\ast}(\omega, \eta)= (\tau^{-1}\omega, (A_{\tau^{-1}\omega})^\ast\, \eta),
\]
with
\[
(A_{\omega})^\ast\, \eta = \eta\circ[ A_{\omega} \times \cdots \times A_{\omega} ].
\]

Applying the argument of Proposition~\ref{prop adjoint has also DS} to $\wedge_m A^\ast$, we obtain the $F_{\wedge_m A^\ast}$-invariant continuous splitting
\[
\wedge_m E^\ast = \Ker(\wedge_m\pi_1^\ast(\omega)) \oplus \wedge_m E_1^\ast(\omega),
\]
where
\begin{align*} 
	\Ker(\wedge_m\pi_1^\ast(\omega)) &= \left\{ \xi_1\in \Lalt{m}{E} \colon \wedge_m \pi_1^\ast(\omega)\, \xi_1 = 0 \right\}, \\
	\wedge_m E_1^\ast(\omega) &= \left\{ \xi_1\in \Lalt{m}{E} \colon \xi_1= \pi_1(\omega)^\ast \xi_1 \right\}.
\end{align*}

By compactness of $\Omega$, there exists a finite open cover $\Omega= \bigcup_{i=1}^l \Omega_i$ and continuous local bases $(\psi_{i,1}(\omega), \ldots, \psi_{i,m}(\omega))$ of $E_1(\omega)$ with $\norm{\psi_{i,j}(\omega)}_E=1$ for $\omega\in\overline{\Omega_i}$. Again by compactness, there exists $C<\infty$ such that the dual bases $(\zeta_{i,1}(\omega), \ldots, \zeta_{i,m}(\omega))$ in $E_1(\omega)^\ast=E_0(\omega)^\perp$ satisfy
\begin{equation}
	\label{eq dual basis estimate}
	\norm{\zeta_{i,j}(\omega)}_{E^\ast} \leq C \qquad \forall\, 1\leq i\leq l,\ 1\leq j\leq m.
\end{equation}
We use the same constant $C$ as in Definition~\ref{def DS}.

Let $\eta_0\in \Ker(\wedge_m\pi_1^\ast(\omega))$ and $\eta_1\in \wedge_m E_1^\ast(\omega)$ be unit vectors:
\[
\norm{\eta_0}_{\wedge_m E^\ast}= \norm{\eta_1}_{\wedge_m E^\ast}=1.
\]
Since $\pi_0(\omega) + \pi_1(\omega)=\id_{E}$,
\begin{align*}
	\eta_0 &= \sum_{|\alpha|<m} \, \eta_0 \circ [ \,\pi_{\alpha_1}(\omega) \times \cdots \times  \pi_{\alpha_m}(\omega) \, ],
\end{align*}
where $\alpha\in \{0,1\}^m$ with $|\alpha|<m$.

Then $(\wedge_m A^\ast)^n_\omega \,\eta_0 = \wedge_m ( A^n_{\tau^{-n}\omega} )^{\ast} \eta_0$ is given by
\begin{align*}
	[ A^n_{\tau^{-n}\omega} ]^\ast \eta_0
	&= \sum_{|\alpha|<m} \, \eta_0 \circ [(\pi_{\alpha_1}(\omega)\circ A^n_{\tau^{-n}\omega} ) \times \cdots \times (\pi_{\alpha_m}(\omega) \circ A^n_{\tau^{-n}\omega})] \\
	&= \sum_{|\alpha|<m} \, \eta_0\circ [ ( A^n_{\tau^{-n}\omega}  \circ \pi_{\alpha_1}(\tau^{-n} \omega) ) \times \cdots \times  ( A^n_{\tau^{-n}\omega} \circ \pi_{\alpha_m}(\tau^{-n} \omega) )].
\end{align*}

For each $\alpha\in \{0,1\}^m$ with $|\alpha|<m$, define
\[
\xi_\alpha^n(\omega) := \eta_0\circ [ ( A^n_{\tau^{-n} \omega}  \circ \pi_{\alpha_1} ) \times \cdots \times  ( A^n_{\tau^{-n} \omega}\circ \pi_{\alpha_m} ) ].
\]
It suffices to prove that
\[
\frac{ \norm{ \xi^n_\alpha(\omega) }_{\Lscr^m(E,\R)} }{ \norm{ [ A^n_{\tau^{-n} \omega} ]^\ast  \eta_1}_{\wedge_m E^\ast} }\le C e^{-c\, n},
\]
for some $C<\infty$ independent of $\omega$.

Choose unit vectors $\varphi_1,\ldots,\varphi_m\in E$ with $\varphi_i\in E_{\alpha_i}(\tau^{-n}\omega)$ realizing the norm of $\xi_\alpha^n(\omega)$. Let $k=|\alpha|<m$ and assume $\alpha=(1,\ldots,1,0,\ldots,0)$. For $\tau^{-n}\omega\in \Omega_r$,
\[
\varphi_i = \sum_{j=1}^m c_{ij}\, \psi_{r,j}(\tau^{-n}\omega), \qquad |c_{ij}|\le C.
\]
Thus,
\begin{align*}
	& \abs{ \xi_\alpha^n(\omega)(\varphi_1, \ldots, \varphi_m ) }  \\
	&\qquad = \abs{ \sum_{(i_1, \ldots, i_k)\in S_k} c_{1, i_1}\, \cdots\, c_{k, i_k}\, \xi_\alpha^n(\psi_{r, i_1},
		\ldots, \psi_{r, i_k},  \varphi_{k+1}, \ldots, \varphi_m ) } \\
	& \qquad \leq k!\, C^k \,  \left( \prod_{i=1}^k  \norm{ A^n_{\tau^{-n} \omega} \psi_{r,i} }_E\right)\,
	\left( \prod_{j=k+1}^m  \norm{ A^n_{\tau^{-n} \omega} \varphi_{j} }_E\right) .
\end{align*}

On the other hand,
\begin{align*}
	\norm{ [ A^n_{\tau^{-n} \omega}]^\ast \eta_1  }_{\wedge_m E^\ast}
	\ge \prod_{i=1}^m  \norm{A^n_{\tau^{-n} \omega} \psi_{r,i}}_E.
\end{align*}
Hence, using Definition~\ref{def DS},
\begin{align*}
	\frac{ \norm{ \xi^n_\alpha(\omega)}_{\Lscr^m(E,\R)} }{ \norm{ [ A^n_{\tau^{-n} \omega} ]^\ast  \eta_1}_{\wedge_m E^\ast} }
	&\le k!\, C^k\, \prod_{j=k+1}^m 
	\frac{ \norm{A^n_{\tau^{-n}\omega}  \varphi_j}_E  }{ \norm{ A^n_{\tau^{-n}\omega}  \psi_{r,j}}_E  }  \\
	&\le k!\, C^k\, \left( C e^{-c\, n} \right)^{m-k}
	\lesssim e^{-c\, n}.
\end{align*}
This proves the first inequality in Definition~\ref{def DS} for $F_{\wedge_m A^\ast}$.

Since $\wedge_m E_1$ is $1$-dimensional and $F_A$ is invertible on $E_1$, the same holds for $F_{\wedge_m A}$ on $\wedge_m E_1$. This action is conformal. The expansion factor of
\[
\wedge_m A: \wedge_m E_1(\omega) \to \wedge_m E_1(\tau\omega)
\]
is
\[
\lambda(\omega) =
\frac{ \norm{\psi_{r,1}^{\omega}\wedge \cdots \wedge \psi_{r,m}^{\omega}}_{\wedge_m E_1(\tau^{-1}\omega)}}
{ \norm{\psi_{s,1}^{\tau\omega}\wedge \cdots \wedge \psi_{s,m}^{\omega}}_{\wedge_m E_1(\omega)}}
\, \left| \det \left[ \zeta_{s,j}^{\tau\omega} (A_{\omega} \psi_{r,i}^{\omega})\right]_{1\le i,j\le m} \right|.
\]
Thus $\wedge_m A^\ast$ has the same expansion factor $\lambda(\tau^{-1}\omega)$, which depends continuously on $\omega$. By compactness of $\Omega$, it admits a uniform positive lower bound, proving the second inequality in Definition~\ref{def DS}.

Finally, by standard results for finite-dimensional cocycles applied to $A|_{E_1}$,
\[
L_1(\wedge_m A, \mu)
= L_1(\wedge_m (A|_{E_1}), \mu)
= \sum_{j=1}^m L_j(A|_{E_1},\mu)
= \sum_{j=1}^m L_j(A,\mu).
\]
\end{proof}

\medskip

\subsection*{Acknowledgments}
The first author was supported by the NSFC grants 12671227, 12271091 and JSTJ-2025-674. 
The second author was supported by  Funda\c{c}\~{a}o para a Ci\^{e}ncia e a Tecnologia (FCT)  through the project CEMS.UL  Ref.   DOI 10.54499/UID/04561/2025.  
The third author was supported by the CNPq research grant 313420/2025-4  and by CAPES Finance Code 001.

\subsection*{AI disclaimer} 
No artificial intelligence assistance has been used in the elaboration of this paper.

\bigskip

%
%%\nocite{*}
%\bibliographystyle{amsplain}
%\bibliography{references}
%

\providecommand{\bysame}{\leavevmode\hbox to3em{\hrulefill}\thinspace}
\providecommand{\MR}{\relax\ifhmode\unskip\space\fi MR }
\providecommand{\MRhref}[2]{%
	\href{http://www.ams.org/mathscinet-getitem?mr=#1}{#2}
}
\providecommand{\href}[2]{#2}

\end{document}